\documentclass[11pt]{amsart}

\usepackage{enumerate}
\usepackage{amssymb}
\usepackage{amsmath,amscd}
\usepackage[colorinlistoftodos]{todonotes}
\usepackage{amsthm}
\usepackage{hyperref}
 \usepackage[capitalise,noabbrev]{cleveref}
\usepackage{cleveref}
\crefname{maintheorem}{theorem}{theorems}
\Crefname{maintheorem}{Theorem}{Theorems}

\newcommand{\Av}{\operatorname{Av}}
\newcommand{\diam}{\operatorname{diam}}

\newcommand{\RR}{\mathbb{R}}
\newcommand{\NN}{\mathbb{N}}

\newtheorem{theorem}{Theorem}

\newtheorem{lemma}[theorem]{Lemma}

\newtheorem*{conjecture}{Conjecture}

\newtheorem{maintheorem}{Theorem}

\theoremstyle{definition}

\theoremstyle{remark}

\title[On the first invariant eigenvalue of a sphere]{On the first eigenvalue of a sphere invariant under a compact or symmetric group}
\date{}

\author[R. A. E. Mendes]{Ricardo A. E. Mendes}
\address{University of Oklahoma\newline
\indent Department of Mathematics\newline
\indent 601 Elm Ave\newline
\indent Norman, OK, 73019-3103, USA}
\email{ricardo.mendes@ou.edu}

\author{Bach Tran}
\address{University of Oklahoma\newline
\indent Department of Mathematics\newline
\indent 601 Elm Ave\newline
\indent Norman, OK, 73019-3103, USA}
\email{bach.n.tran-1@ou.edu}



\thanks{R.~M. and B.~T. have been supported by NSF grant DMS-2506409.}

\begin{document}
\begin{abstract}
We show that the first (positive) $G$-invariant eigenvalue of the sphere $S^{n-1}$  is at most $D n^2$, where $G$ is a compact subgroup of $O(n)$ not acting transitively on the sphere, $n\geq 3$, and  $D$ is a constant independent of $G$ and $n$.

For $G$ finite and isomorphic to a symmetric group in $d$ letters with $d\geq 10$, we improve the upper bound to $4(n+2)$, thus establishing a special case of a conjecture of E. Bannai about spherical designs.
\end{abstract}
\maketitle

\section{Introduction}
It is well known that the spectrum of the Laplace operator on functions on the unit sphere $S^{n-1}$ is given by $k(k+n-2)$, for $k=0,1,2, \ldots$. Given a compact subgroup $G<O(n)$, the $G$-invariant spectrum is defined as the subset of eigenvalues for which a non-zero, $G$-invariant eigenfunction exists. This article concerns upper bounds on the first positive $G$-invariant eigenvalue $\lambda_1^G(S^{n-1})$, and their asymptotic behavior as $n\to\infty$.

In our first main result, $G$ is an arbitrary compact subgroup: 
\begin{maintheorem}\label{MT1}
There exists a constant $D$ such that, for every $n\geq 3$ and every compact subgroup $G<O(n)$ not acting transitively on $S^{n-1}$, the first $G$-invariant eigenvalue $\lambda_1^G(S^{n-1})$ of the $(n-1)$-sphere satisfies
\begin{align*}
    \lambda_1^G(S^{n-1})\leq Dn^2.
\end{align*}
\end{maintheorem}

The proof of \Cref{MT1} combines the diameter gap theorem in \cite{GLLM19} with estimates on the first Dirichlet eigenvalue of spherical caps.

A consequence of \Cref{MT1} is that every complete Riemannian orbifold $X^{n-1}$ (where $n\geq 3$) with constant sectional curvature $+1$ has $\lambda_1(X)\leq Dn^2$. Indeed, such orbifolds are exactly the spaces of the form $S^{n-1}/G$ for $G<O(n)$ a finite subgroup (see e.g. \cite[page 1759]{Lange23}), and the first positive eigenvalue of $X$ is  defined exactly as $\lambda_1^G(S^{n-1})$, see e.g. \cite[page 689]{LL24}. The special case where  $G$ acts freely on the sphere corresponds precisely to $X$ being a complete Riemannian manifold with constant curvature $+1$, and in this case $\lambda_1^G(S^{n-1})$ coincides with the first eigenvalue in the usual sense. We refer to \cite{spaceforms} for the computation of the first eigenvalue of every such space. 

Our second main result concerns the case where $G$ is a symmetric group:
\begin{maintheorem}\label{MT2}
    Let $G=S_d$ be the symmetric group in $d$ letters, with $d\geq10$, and let $G$ act by orthogonal transformations on $\RR^n$, where $n\geq 3$. Then 
\[
 \lambda_1^G(S^{n-1})\leq 4(n+2).
\]
\end{maintheorem}

\Cref{MT1} and \Cref{MT2} can be rephrased as follows in terms of Invariant Theory via spherical harmonics (see \Cref{S:symmetric} below for more details):  \Cref{MT1} (respectively \Cref{MT2}) is equivalent to the existence of a $G$-invariant homogeneous polynomial of degree bounded by a linear function of $n$ (resp. degree at most four) which is not radial. In the proof of \Cref{MT2}, this polynomial is defined by a simple formula, and proved non-radial using explicit models for $S_d$-representations (Specht modules), see \Cref{BannaiSymmetric} below.

The initial motivation for this article came from work of Eiichi Bannai on ``spherical designs'', including the following theorem and conjecture, which we formulate in the language of Invariant Theory (see \cite{Bannai84} and \cite[Section 3]{BB09}):
\begin{theorem}[Bannai's Theorem]
For every $n\geq 3$ there exists $f(n)$ such that, for every finite subgroup $G<O(n)$, there exists a non-constant harmonic homogeneous $G$-invariant polynomial $P$ of degree at most $f(n)$.
\end{theorem}
\begin{conjecture}[Bannai's Conjecture]
The upper bound $\deg(P)\leq f(n)$ in the theorem above can be replaced with a dimension-independent bound.
\end{conjecture}
\Cref{MT1} implies that $f(n)$ can be taken to depend linearly on $n$. (The original article \cite{Bannai84} does not seem to comment on the asymptotic behavior of $f(n)$ as $n\to\infty$.) \Cref{MT2}  implies Bannai's conjecture in the special case where $G$ is any symmetric group, because the groups $S_d$ for $d<10$ have only a finite number of irreducible representations, and reducible representations always have a non-radial degree two invariant polynomial (see \Cref{S:symmetric}). In general, Bannai's conjecture is equivalent to the geometric statement that $\lambda_1^G(S^{n-1})\leq Cn$ for all finite $G$ and $n\geq3$, for some constant $C$ independent of $G,n$.

\textbf{AI disclosure.}
The research problems, strategies and main ideas came from the authors. OpenAI's ChatGPT was used to explore possible proof approaches, especially in Theorem B, and to search the literature. All results and proofs were written and verified by the authors, who assume full responsibility for the content. In the final stage of preparation, ChatGPT was also used to proofread the manuscript. The manuscript contains no AI-generated text.

\section{Compact groups and the proof of \Cref{MT1}}
We will assume basic definitions and facts in Spectral Geometry, such as the Dirichlet problem, eigenvalues and eigenfunctions, Monotonicity of Domain, etc. We refer the reader to \cite{Borthwick,LMP23} as general references on these topics.

We will use the notation $B(x,\delta,S^{n-1})$ for the geodesic ball of radius $\delta$, centered at $x\in S^{n-1}$. For an open subset $\Omega\subset S^{n-1}$, we will denote by $H^1(\Omega)$ the Sobolev space of square-integrable functions with square-integrable first derivatives, and by $H^1_0(\Omega)\subset H^1(\Omega)$ the closure in the Sobolev norm of the subspace of smooth functions with compact support in $\Omega$.

The proof of \Cref{MT1} will use the following estimate on the first Dirichlet eigenvalue of spherical caps:
\begin{lemma}\label{L:cap}
Fix $0<\delta<\pi/2$. Then, for all $n\geq 3$, and all $x\in S^{n-1}$, the first Dirichlet eigenvalue satisfies:
\[\lambda_1(B(x,\delta,S^{n-1}))< \frac{n^2}{\delta^2}.\] 
\end{lemma}
\begin{proof}



Using Cheng's result \cite[Theorem 1.1, page 290]{cheng}, we obtain
\begin{align*}
    \lambda_1(B(x,\delta,S^{n-1}))\leq \lambda_1(V_{n-1}(0,\delta)),
\end{align*}where $\lambda_1(V_{n-1}(0,\delta))$ is the first  Dirichlet eigenvalue of a Euclidean ball $V_{n-1}(0,\delta)$ of radius $\delta$ in the $(n-1)$-dimensional Euclidean space.

By \cite[page 175]{Borthwick}, $\lambda_1(V_{n-1}(0,1))=j_{\frac{n-3}{2}}^2$, hence, by scaling,
\begin{align*}
    \lambda_1(V_{n-1}(0,\delta))=\frac{j_{\frac{n-3}{2}}^2}{\delta^2},
\end{align*}where $j_{\frac{n-3}{2}}$ is the first positive zero of the Bessel function of the first kind of order $\frac{n-3}{2}$.

 Then, using the upper bound for $j_{\frac{n-3}{2}}$ in \cite[page 486]{watson}, we obtain
\begin{align*}
    j_{\frac{n-3}{2}}<\sqrt{2\left(\frac{n-3}{2}+1\right)\left(\frac{n-3}{2}+3\right)}=\sqrt{\frac{(n-1)(n+3)}{2}}\leq n.
\end{align*}

Therefore,
\begin{align*}
    \lambda_1(B(x,\delta,S^{n-1}))\leq \frac{j_{\frac{n-3}{2}}^2}{\delta^2}<\frac{n^2}{\delta^2}.
\end{align*}
\end{proof}

\begin{proof}[Proof of \Cref{MT1}]


By \cite{GLLM19}, there exists $0<\delta<\pi/2$ (independent of $n,G$) such that the diameter of the orbit space satisfies
\[\diam (S^{n-1}/G)> 2\delta.\]

Let $x,y\in S^{n-1}$ whose orbits $Gx,Gy$ are at distance larger than $2\delta$ from each other. In other words, the ``tubes'' 
\[T_x=\cup_{g\in G}B(gx,\delta,S^{n-1}) \quad ,\quad T_y=\cup_{g\in G}B(gy,\delta,S^{n-1}) \]
are disjoint.


Since $G$ is compact, it is a finite extension of a connected group, and so $T_x$ has a finite number of connected components $T_1, \ldots, T_k$, and we may assume $T_1$ contains $x$. Moreover, $G$ acts transitively on the set of connected components, so we can write $T_j=g_j T_1$, with $g_j\in G$ and $g_1=1$.

By Monotonicity of Domain and \Cref{L:cap}, the first Dirichlet eigenvalues satisfy $\lambda_1(T_1)\leq \lambda_1(B(x,\delta,S^{n-1}))\leq n^2/\delta^2$. Since $T_1$ is connected, its first Dirichlet eigenvalue is simple --- see \cite[Theorem 6.34]{Borthwick} for domains in Euclidean space, whose proof carries over to domains in manifolds, as treated in \cite[Section 9.4.1]{Borthwick}. Therefore any associated eigenfunction is invariant under $G_{T_1}$ (the stabilizer of $T_1$ in $G$). Let $u_0$ be such a  non-zero eigenfunction, and define $u\colon T_x\to \RR$ by $u(g_j z)=u_0(z)$ for $z\in T_1$. By construction, $u$ is a $G$-invariant eigenfunction of $T_x$ corresponding to an eigenvalue at most $n^2/\delta^2$. In particular, $u\in H^1_0(T_x)$ and $\int_{T_x} \|\nabla u\|^2\leq \frac{n^2}{\delta^2}\int_{T_x} u^2$.

Applying the same reasoning to $T_y$, we obtain a non-zero $G$-invariant function  $v\in H^1_0(T_y)$ with $\int_{T_y} \|\nabla v\|^2\leq \frac{n^2}{\delta^2}\int_{T_y} v^2$.

Let $\tilde{u},\tilde{v}\in H^1(S^{n-1})$ be the extensions by zero of $u,v$, and choose scalars $a,b\in\RR$ such that $f=a\tilde{u}+b\tilde{v}\in H^1(S^{n-1})$ is non-zero and orthogonal to the constant functions with respect to the $L^2$ inner product.  

Using the fact that $T_x,T_y$ are disjoint, the Rayleigh quotient for $f$ satisfies 
\[\frac{\int_{S^{n-1}} \|\nabla f\|^2}{\int_{S^{n-1}}f^2}=\frac{a^2\int_{T_x} \|\nabla u\|^2+b^2 \int_{T_y} \|\nabla v\|^2}{a^2\int_{T_x}u^2+b^2\int_{T_y}v^2}\leq n^2/\delta^2.\]
Since $f$ is $G$-invariant and orthogonal to constants, the variational characterization of the first eigenvalue yields 
\[\lambda_1^G(S^{n-1})\leq n^2/\delta^2.\]
\end{proof}

\section{Symmetric groups and the proof of \Cref{MT2}}\label{S:symmetric}
The main goal of this section is to prove  \Cref{MT2}. We first recall some basic facts.

\subsection*{Spherical harmonics}
Denote by $x_1, \ldots, x_n$ the standard coordinates in $\RR^n$, and let 
\[r^2=x_1^2+\cdots +x_n^2.\]
Denote by $\RR[x_1, \ldots, x_n]$ the polynomial algebra,  by $\RR[x_1, \ldots, x_n]_k$ the space of all homogeneous polynomials of  degree $k$, and by $\mathcal{H}_k\subset \RR[x_1, \ldots, x_n]_k$ the subspace  of all harmonic homogeneous polynomials of  degree $k$. By e.g.  \cite[Ex. 12, page 118]{HoweTan}, one has the $O(n)$-invariant direct sum decomposition
\[\RR[x_1, \ldots, x_n]_k=\mathcal{H}_k \oplus r^2\mathcal{H}_{k-2}\oplus \cdots .\]
It is  well-known that the eigenspace of $S^{n-1}$ associated to the eigenvalue $k(k+n-2)$ is isomorphic to $\mathcal{H}_k$ via the restriction map to $S^{n-1}$.

Let $G<O(n)$ be a compact subgroup, not acting transitively on the sphere $S^{n-1}$, and consider its action on all the spaces mentioned above. For any given $k$, the following are equivalent:
\begin{itemize}
    \item $\lambda_1^G(S^{n-1})\leq k(k+n-2)$
    \item $\mathcal{H}^G_j\neq 0$ for some $0<j\leq k$
    \item There exists some $G$-invariant $P\in \RR[x_1, \ldots, x_n]^G_j$, for some $0<j\leq k$, which is not radial, that is, not a scalar multiple of $(r^2)^{j/2}$.
\end{itemize}

\subsection*{Representation theory of symmetric groups.} (See e.g. \cite[Lecture 4]{FultonHarris}.)
Let $S_d$ denote the symmetric group in $d$ letters. The complex irreducible representations of $S_d$ are in one-to-one correspondence with the partitions of $d$, and  they are all defined over the rationals. In particular, complexification gives a bijection between real irreducible representations and complex irreducible representations. 

\vspace{0.3in}

Note that if a real orthogonal $G$-representation is reducible, with a proper non-zero invariant subspace $V$, then the norm squared of the orthogonal projection onto $V$ gives a non-radial $G$-invariant degree two polynomial. Together with the above facts about spherical harmonics and $S_d$-representations, the proof of \Cref{MT2} reduces to:
\begin{theorem}\label{BannaiSymmetric}
Let $S_d$ be the symmetric group in $d$ letters, let $\lambda$ be a partition of $d$ and $V_\lambda$ the corresponding real irreducible representation of $S_d$. Denote by $\langle\cdot,\cdot\rangle$ an invariant inner product on $V_\lambda$, and define $Q\colon V_\lambda\to\RR$ by:
\[Q(x)=\sum_{\tau}\langle x, \tau x\rangle^2 \]
where the sum is over all transpositions $\tau\in S_d$. 

Suppose furthermore that $d\geq 10$ and $V_\lambda$ is isomorphic to neither the trivial nor the alternating representation.

Then $Q$ is a non-radial homogeneous polynomial of degree four which is invariant under $S_d$.
\end{theorem}

The strategy of the proof that $Q$ is  non-radial is to estimate the average of $Q$ on the unit sphere in $V_\lambda$ (\cref{ave}), and then find a unit vector at which $Q$ attains a value strictly larger than the average (\cref{bigvalue}). Before proceeding we need a preparatory lemma.

\begin{lemma}\label{prep}
Let $\lambda=(\lambda_1, \lambda_2, \ldots)$ be a partition of $d$ (and also the corresponding Young diagram), and $V_\lambda$ the corresponding real irreducible representation of $S_d$. Denote by $\chi_\lambda$ its character. Denote by $\lambda'$ the conjugate partition to $\lambda$. Define the following quantities:
\[R=\sum_i \binom{\lambda_i}{2} \quad , \quad  C=\sum_i \binom{\lambda'_i}{2} \quad , \quad S=R+C \quad , \quad N=\binom{d}{2} ,\]
(where by convention $\binom{1}{2}=0$).
Then:
\begin{enumerate}[(a)]
\item $R=\sum_{(i,j)\in\lambda}(j-1)$ and $C=\sum_{(i,j)\in\lambda}(i-1)$.
\item $\chi_\lambda(\tau)=(R-C)\dim (V_\lambda) / N$ for every transposition $\tau\in S_d$.
\item If $d\geq 10$, then $S\geq 2d$.
\item If $V_\lambda$ is isomorphic to neither the trivial nor the alternating representation, then $|R-C|<S<N$.
\end{enumerate}
\end{lemma}

\begin{proof}
\begin{enumerate}[(a)]
\item For the formula for $R$, use $\binom{\lambda_i}{2}=0+1+\cdots +(\lambda_i-1)$, and similarly for $C$. 
\item By (a), $R-C=\sum_{(i,j)\in\lambda}(j-i)$, so this follows from a formula of Frobenius, see e.g. \cite[Exercise 4.17(c)]{FultonHarris}, or \cite[Chapter I, Section 7, Example 7]{Macdonald}.
\item Using (a), $S=\sum_{(i,j)\in\lambda}(i+j-2)$. In the quadrant $\NN\times\NN$, there is one box where $i+j-2$ achieves the value $0$, two boxes with value $1$ etc. The Young diagram $\lambda$ is contained in this quadrant, and hence $S$ is at least the partial sum with $d$ terms of the series 
\[ 0+1+1+2+2+2+3+3+3+3+4+\ldots\]
 The first $10$ terms add to $20$ and the subsequent terms are at least $4$. Thus, for $d\geq 10$, we have $S\geq 20+ 4(d-10)$, and therefore $S\geq 2d$.
\item First recall that $V_\lambda$ is trivial if and only if $\lambda=(d)$, and $V_\lambda$ is alternating if and only if $\lambda=(1,1,\ldots, 1)$.

Since $R,C\geq 0$, we have $|R-C|\leq R+C$ with equality exactly when one of $R,C$ is zero, which by definition is equivalent to $\lambda=(1,1,\ldots, 1)$ or $\lambda=(d)$.

Write the sum $S=\sum_{(i,j)\in\lambda}(i+j-2)$ row-by-row: \[ (0+1+\ldots+(\lambda_1-1))+(1+2+\ldots+\lambda_2)+(2+3+\ldots+(\lambda_3+1))+\ldots\]
This is term-by-term bounded from above by $0+1+2+\ldots +(d-1)=N$, thus $S\leq N$. Moreover, equality holds only if the corresponding terms are all equal, which is equivalent to either $\lambda=(d)$ or $\lambda=(1,1,\ldots,1)$.
\end{enumerate}
\end{proof}

\begin{lemma}[Average]\label{ave}
Retain the notations and assumptions in \cref{BannaiSymmetric,prep}. Denote by $\Av(Q)$ the average value of $Q$ on the unit sphere in $V_\lambda$, with respect to the canonical measure. Then 
\[\Av(Q)\leq \frac{(R-C)^2(d-1) +2N^2}{N(d+1)}.\]
\end{lemma}

\begin{proof}
To simplify notation, let $f=\dim V_\lambda$,  $t=\chi_\lambda((12))$, and $e=(f+t)/2$.

Every transposition $\tau$ acts on $V_\lambda$ by a linear transformation with two eigenvalues: $1$ with multiplicity $e$ and $-1$ with multiplicity $f-e$. Thus, in an appropriate basis, the corresponding quadratic form is given by 
\[\langle x,\tau x\rangle = \sum_{i=1}^{e}x_i^2 - \sum_{i=e+1 }^{f}x_i^2. \]
Squaring  and expanding we obtain $f$ terms of the form $x_i^4$; $2e(f-e)$ terms of the form $-x_i^2 x_j^2$ with $i\neq j$; and $2\binom{e}{2}+ 2\binom{f-e}{2}$ terms of the form $+x_i^2 x_j^2$ with $i\neq j$.

Since the average of $x_i^4$ (resp. $x_i^2 x_j^2$ with $i\neq j$) on the unit sphere $S^{f-1}$ is equal to $\frac{3}{f(f+2)}$ (resp. $\frac{1}{f(f+2)}$), we obtain 
\[\Av(\langle x,\tau x\rangle^2)=f \frac{3}{f(f+2)} + \left(2\binom{e}{2}+ 2\binom{f-e}{2}- 2e(f-e)\right)\frac{1}{f(f+2)}, \]
which is, in particular, independent of $\tau$. Simplifying this expression, and noting that $S_d$ has $N$ transpositions, we obtain
\[\Av(Q)=N\frac{2f+t^2}{f(f+2)}.\]
By \cref{prep}(b), we have $t=f(R-C)/N$. Substituting and re-arranging,  we obtain
\[\Av(Q)=\frac{(R-C)^2}{N}+ \frac{2N^2-2(R-C)^2}{N(f+2)}.\]
Since $2N^2>2 (R-C)^2$ by \cref{prep}(d), this quantity is decreasing in $f$ for $f>-2$. Since $V_\lambda$ is neither the trivial nor the alternating representation, and $d\geq 10$, we have $f=\dim V_\lambda\geq d-1$ (see e.g. \cite[Exercise 4.14]{FultonHarris}). Therefore 
\[\Av(Q)\leq\frac{(R-C)^2}{N}+ \frac{2N^2-2(R-C)^2}{N(d+1)}.\]
which, after simplification, yields the desired inequality.
\end{proof}

\begin{lemma}[Large value]\label{bigvalue}
Retain the notations and assumptions  in \cref{BannaiSymmetric,prep}. There exists a unit vector $x\in V_\lambda$ such that $Q(x)\geq \max\{R,C\}$.
\end{lemma}

\begin{proof}
We first recall the explicit description of $V_\lambda$ as a Specht module, and use notations from \cite[Chapter 4]{James}. We have a fixed partition $\lambda$, with corresponding Young diagram. Each tableau $t$ for this Young diagram yields the corresponding Young tabloid $\{t\}$, the subgroup $C_t$ of all permutations preserving the columns of $t$, and  the associated polytabloid $e_t=\{t\} K_t$, where $K_t$ is the corresponding signed column sum
\[ K_t=\sum_{g\in C_t} \operatorname{sign}(g) g\]
These polytabloids span $V_\lambda$. 

Note that each such polytabloid $e_t$ lies in the $-1$ eigenspace of each transposition $\tau\in C_t$, because  $K_t \tau=-K_t$. Since there are $C=\sum_i \binom{\lambda'_i}{2}$ such transpositions, we obtain 
\[Q(e_t)\geq C \| e_t\|^4.\]

On the other hand, recall that $V_{\lambda'}$ is isomorphic to the tensor product of $V_\lambda$ with the alternating representation. Under the resulting identification of vector spaces with inner products $V_{\lambda'}\simeq V_\lambda$, the  action of any $g\in S_d$ on $V_\lambda$ versus $V_{\lambda'}$ differs by a factor of $\operatorname{sign}(g)$, and thus the corresponding polynomials $Q$ are equal. Since conjugation of partitions swaps the quantities $R,C$, the argument above applied to $V_{\lambda'}$ and pulled back to $ V_\lambda$ gives a  non-zero vector $v\in V_\lambda$ such that \[Q(v)\geq R \| v\|^4.\]

Therefore there exists a unit vector $x\in V_\lambda$ such that $Q(x)\geq \max\{R,C\}$.
\end{proof}

\begin{proof}[Proof of \cref{BannaiSymmetric}]
The function $Q$ is clearly a homogeneous polynomial of degree four. It is $S_d$-invariant because the action is by orthogonal transformations, and the set of all transpositions in $S_d$ is invariant under conjugation by elements of $S_d$.

To show that $Q$ is non-radial, we use notations from  \cref{prep,ave}. Denote by $M=\max\{R,C\}$. We will show that $M$ is strictly larger than the upper bound for $\Av(Q)$ given in \cref{ave}, which will imply by \cref{bigvalue} that the restriction of $Q$ to the unit sphere is not constant, and hence that $Q$ is not contained in the algebra generated by $r^2$. Equivalently, we will show that $g(M)<0$, where
\[g(x)=(2x-S)^2(d-1)+2N^2-xN(d+1).\]
Since $M\in[S/2, S]$, and $g$ is quadratic and concave up, it suffices to show that $g(S/2)<0$ and $g(S)<0$.

Indeed,
\[g(S/2)=2N^2-(S/2)N(d+1)\leq 2N^2-dN(d+1)<0\]
because $S\geq 2d$ by \cref{prep}, and  $N=d(d-1)/2$.

Finally,
\[g(S)=S^2(d-1)+2N^2-SN(d+1)=(d-1)(S-N)(S-d),\]
which is negative because $2d\leq S<N$ by \cref{prep}.
\end{proof}

\bibliography{ref,ref2}
\bibliographystyle{alpha}

\end{document}